\documentclass[11pt,a4paper]{article}
\usepackage[T1]{fontenc}
\usepackage{lmodern,microtype}
\usepackage[margin=25mm]{geometry}
\usepackage{amsmath,amssymb,amsthm,mathtools}
\usepackage[nocompress]{cite}
\usepackage[colorlinks=true,linkcolor=blue!50!black,urlcolor=blue!50!black,citecolor=blue!50!black]{hyperref}
\usepackage{xcolor}
\newtheorem{theorem}{Theorem}[section]
\newtheorem{prop}[theorem]{Proposition}

\newtheorem{lemma}[theorem]{Lemma}
\newtheorem{remark}[theorem]{Remark}
\newcommand{\HH}{\mathbb H}
\renewcommand{\H}{\mathcal{H}}
\renewcommand{\SS}{\mathcal{S}}
\newcommand{\Dy}{\mathcal{D}}
\newcommand{\DD}{\mathcal{D}}
\newcommand{\D}{\mathbb{D}}
\newcommand{\R}{\mathbb{R}}
\newcommand{\C}{\mathbb{C}}
\newcommand{\EE}{\mathbb E}
\newcommand{\RR}{\mathcal R}
\newcommand{\LL}{\mathcal L}
\newcommand{\one}{\mathbf1}

\makeatletter
\renewcommand\paragraph{\@startsection{paragraph}{4}{\z@}{1.5ex \@plus .5ex \@minus .2ex}{-1em}{\normalfont\scshape}}
\makeatother
\newcommand{\step}[1]{\textsc{#1}}
\title{The Bergman projection via averages of dyadic sparse operators}
\author{Adem Limani and Sandra Pott}
\date{\today}
\begin{document}
\maketitle

\begin{abstract} \noindent We demonstrate that the classical Bergman projection, as well as its maximal counterpart, can both be expressed as averages of positive sparse dyadic operators, in analogy with Petermichl's representation of the Hilbert transform. As an application, we prove operator-weighted $L^p$ bounds for both operators, extending a result of Aleman and Constantin from $L^2$ to $L^p$. These bounds are independent of the dimension, and hence remain valid for operator-valued weights in infinite dimensions, in contrast to the Hilbert transform, which may fail to be bounded there. A key ingredient for the extension is a new $L^p$ version of the Cotlar--Stein almost orthogonality principle, which also leads to sharp operator-weighted bounds for sparse operators on $L^p$.
\end{abstract}

\section{Introduction}\label{sec:intro}
\subsection{Background}

An influential idea in the theory of weighted estimates within harmonic analysis has been to recover certain linear operators as averages of simpler dyadic models. A primary motivation for this program was S. Petermichl's remarkable representation of the Hilbert transform
\[
Hf(x)=\frac1\pi\operatorname{p.v.}
       \int_{\mathbb R}\frac{f(y)}{x-y}\,dy,
\]
in terms of translations and dilations of the dyadic Haar shift and leading, among other results, to the linear bound for the weighted Hilbert transform in terms of the $A_2$ characteristic of the weight, see \cite{Pet, Pet1}. Later, T. Hyt\"onen gave in \cite{Hyt08} a direct probabilistic formulation, which we describe below.
Let  $\omega=\{\omega_j\}_{j\in\mathbb Z}\in\{0,1\}^{\mathbb Z}$, and $1\leq r<2$, and consider the dyadic grid
\[
 \Dy^{\omega,r}
 :=
 \left\{
 r\bigl([j2^k,(j+1)2^k)+\tau_k(\omega)\bigr):
 j,k\in\mathbb Z
 \right\},
 \qquad
 \tau_k(\omega):=\sum_{\ell<k}2^\ell\omega_\ell.
\]
Here $\Dy:=\Dy^{0,1}$ is the standard dyadic grid. Consider the associated dyadic Haar shifts
\[
T^{\omega,r}f
:=
\frac1{\sqrt2}
\sum_{I\in\Dy^{\omega,r}}
\langle f,h_I\rangle
\bigl(h_{I_-}-h_{I_+}\bigr),
\]
where
$h_I=|I|^{-1/2}(\mathbf1_{I_-}-\mathbf1_{I_+})$ denotes the Haar function of $I$, and $I_-,I_+$ are the left and right dyadic children of $I$, respectively. The following  identity was obtained in \cite{Hyt08}:
\begin{equation}\label{EQ:HILHAAR}
Hf
=
-\frac8\pi
\int_{[1,2)}
\int_{\{0,1\}^{\mathbb Z}}
T^{\omega,r}f\,d\beta(\omega)\,\frac{dr}{r},
\end{equation}
where $d\beta$ denotes the product Bernoulli probability measure on $\{0,1\}^{\mathbb{Z}}$, with each coordinate $\omega_j$ taking the values $0$ and $1$ with equal probability. This identity holds in the strong operator topology on $L^p(\mathbb R)$ for every $1<p<\infty$.

The representations in \cite{Pet,Hyt08} 
intimately connect the localization of a dyadic shift with the translation and dilation symmetries of the Hilbert transform. In fact, the principal idea is that, up to a multiplicative constant, the Hilbert transform is the unique bounded operator on $L^2(\mathbb R)$ that commutes with translations and positive dilations and anticommutes with reflection. Thus, starting with Haar shifts as building blocks and averaging in such a way that these symmetries are satisfied, one obtains a constant multiple of the Hilbert transform. It then remains to compute the constant and verify that it is nonzero.

A similar approach exploiting symmetries of the Riesz transforms and the Ahlfors-Beurling transform, leading to integral representations of the operator in question, sharp weighted bounds, and deep results in the theory of quasiregular maps, was taken in Petermichl \cite{Pet2}, Petermichl-Volberg \cite{PetVol} and  Dragi\v cevi\'c-Petermichl-Volberg \cite{DPV1}.

In \cite{Hyt12}, Hyt\"onen proved a representation similar to that in \eqref{EQ:HILHAAR} for general Calder\'on--Zygmund operators, using averages of sums of dyadic shifts of varying complexity, with paraproduct terms accounting for the noncancellative parts. This representation, together with the linear bound for weighted paraproducts by
Beznosova \cite{Beznosova},
served as a central ingredient in his proof of the linear bound for all Calder\'on--Zygmund operators,
the so-called $A_2$-Theorem.

\subsection{Purpose and aims}

In this note, we show that the classical Bergman projection
\begin{equation}\label{eq:disc}
 P_{\mathbb{D}} f(z)=\frac1\pi\int_{\mathbb{D}}
                \frac{f(w)}{(1-z\bar w)^2}\,dA(w),
\end{equation}
admits an exact representation as an average of elementary sparse dyadic operators, where $dA=dx\,dy$ denotes Lebesgue area measure on the unit disc $\D$. The Bergman projection is the orthogonal projection of $L^2(\mathbb{D},dA)$ onto its analytic subspace, and as such, it plays a fundamental role in complex function theory. It was previously established in the work of the second author and Reguera \cite{PR} that simple sparse dyadic operators can be used to uniformly bound the (maximal) Bergman projection, and to establish sharp weighted bounds. While the pointwise bound obtained in \cite{PR} was sufficient to extract the sharp linear bound for weighted Bergman projection in terms of the B{\'e}koll{\'e}-Bonami characteristic defined below in the scalar setting, it is not  suitable for direct generalizations to the vector setting, in contrast to the representations named above. The authors of the current paper obtained a nontrivial generalization to the setting of matrix weights in \cite{LP}. Our current representation of \eqref{eq:disc} in terms of sparse dyadic operators in Theorem \ref{thm:main} is a much more flexible tool, and we will explore some of the consequences in Section \ref{sec:4}.

A related construction appears in the work of Dragi\v{c}evi\'c and Volberg \cite{DV}, see also \cite{DPV}, who represent the
Ahlfors--Beurling transform by averaging martingale transforms over translations, dilations and rotations. As in the case of the Hilbert transform in \cite{Pet,Hyt08}, symmetry characterizes the operator up to a scalar multiple. Indeed, the Hilbert transform is, up to a scalar multiple, the only operator which commutes with translations and dilations and is odd, while the Ahlfors--Beurling transform is characterized in the same way, with oddness replaced by rotational covariance. These characterizations guide both the choice of building
blocks and the averaging procedure. For the Bergman projection, no equally direct characterization is available, hence the difficulties lie in both finding the suitable building blocks and 
averaging them appropriately. This problem was already discussed by the first author in his doctoral thesis \cite{LimaniPhD}, in the spring of 2022. 

\subsection{Main result}

It will be convenient to carry out the construction in the upper half-plane $\HH:=\{z\in\mathbb C:\Im z>0\}$. A conformal change of variable enables us to retrieve a representation in the unit disc $\D$. In the setting of $\HH$, the Bergman projection $B$ and its maximal counterpart $B^+$ are defined as the integral operators
\begin{equation}\label{eq:bergman}
 Bf(z)=-\frac1\pi\int_{\HH}\frac{f(w)}{(z-\bar w)^2}\,dA(w),
 \qquad
 B^+f(z)=\frac1\pi\int_{\HH}\frac{f(w)}{|z-\bar w|^2}\,dA(w).
\end{equation}

\paragraph{Random dyadic grids and sparse operators.}
We introduce the dyadic model operators that will serve as our building blocks. Let $\omega=(\omega^{(1)},\omega^{(2)})\in(\{0,1\}^{\mathbb Z})^2$, $1\le r<2$, and $0\le\theta<2\pi$. In terms of the one-dimensional grids introduced above, we introduce the family of dyadic random rectangles
\begin{equation}\label{EQ:RRGRID}
 \RR^{\omega,r,\theta}:=
 \left\{
 re^{i\theta}(2I+iJ):
 I\in\Dy^{\omega^{(1)},1},\quad
 J\in\Dy^{\omega^{(2)},1},\quad |I|=|J|
 \right\},
\end{equation}
where $2I+iJ:=\{2x+iy:x\in I,\ y\in J\}$. In other words, we first stretch the horizontal side of each dyadic square by a factor of two, then dilate by $r$, and finally rotate through the angle $\theta$, and the resulting rectangles have side lengths $2r2^k,r2^k$, with $k\in\mathbb Z$. Now, it is not difficult to verify that $\RR$ is a nested dyadic grid, that is, whenever $R,S \in \RR$ with $R\cap S\neq\varnothing$, then either
\[
 R\subseteq S,
 \qquad\text{or}\qquad S\subseteq R.
\]
Whenever the parameters $(\omega,r,\theta)$ are fixed and understood, we simply write $\RR=\RR^{\omega,r,\theta}$ for brevity.

We now let $\mathcal{S}_\RR$ denote the family of rectangles in $\RR$, whose intersection with both the lower and upper half-plane has positive area. We now define the associated sparse dyadic model operators
\begin{equation}\label{eq:operator}
 L_{\RR}f(z)=\sum_{R\in\mathcal{S}_\RR}
 \frac{\one_R(z)}{|R|}\int_{\bar R\cap\HH}f(w)\,dA(w),
 \qquad z\in\HH,
\end{equation}
where $\bar R=\{\bar z:z\in R\}$ is the rectangle reflected across $\R$. Indeed, we shall see in Lemma~\ref{lem:sparse} that $\mathcal S_\RR$ forms a $1/4$-sparse family. In passing, we mention that one could also define $L_\RR$ in \eqref{eq:operator} by summing over the entire grid $\RR$, in view of the observation that only the rectangles in $\mathcal S_\RR$ contribute to the sum. Indeed, whenever $R\in\RR\setminus\mathcal S_\RR$, then either $R\cap\HH$ or $\bar R\cap\HH$ has zero area. 

Here and throughout, we shall denote by $|E|$ the Lebesgue measure of a measurable set $E\subseteq\R^d$, that is, its length if $d=1$ and its area if $d=2$, and we shall always make the dimensional context clear from the set, so no ambiguity arises.

We equip the dilation and rotation parameters with the product measure
\[
 d\mathbb Q(r,\theta):=
 \frac{dr}{r\log2}\otimes\frac{d\theta}{2\pi},
 \qquad (r,\theta)\in[1,2)\times[0,2\pi).
\]
The normalization makes $\mathbb Q$ a probability measure.  The two sequences $\omega^{(1)}$ and $\omega^{(2)}$ are chosen
independently with the product Bernoulli probability measure $\beta$.
We denote integration with respect to
$\beta\otimes\beta\otimes\mathbb Q$ by $\EE$, that is,
\[
 \EE F=
 \int_{[1,2)\times[0,2\pi)}
 \int_{(\{0,1\}^{\mathbb Z})^2}
 F(\omega,r,\theta)\,
 d(\beta\otimes\beta)(\omega)\,d\mathbb Q(r,\theta).
\]

\paragraph{The representation formula.}

The principal result of this note consists in the following representation formulas.

\begin{theorem}\label{thm:main}
There exists a numerical constant $c_0>0$ such that
\begin{equation}\label{eq:representation}
 B^+f=2\log2\,\EE\bigl[L_{\RR}f\bigr],
 \qquad
 Bf=-\frac{2\log2}{c_0}\,
       \EE\bigl[e^{-2i\theta}L_{\RR}f\bigr],
 \qquad f\in L^p(\HH),\ 1<p<\infty.
\end{equation}
The integrals are understood as Bochner integrals in $L^p(\HH)$, and the identities hold pointwise for continuous compactly supported functions in $\HH$.

\end{theorem}

The numerical constant $c_0$ appearing in \eqref{eq:representation} is given by the integral
\begin{equation}\label{eq:constant}
 c_0:=4\int_0^1\!\int_0^1
 (1-u)(1-v)\frac{4u^2-v^2}{4u^2+v^2}\,du\,dv.
\end{equation}
By elementary integration, this constant can be computed explicitly, although the resulting expression is less elegant than the constant $8/\pi$ in the Petermichl--Hyt\"onen representation \eqref{EQ:HILHAAR},
\[
 c_0=\frac{10\arctan\frac12-\pi}{3}+\frac83\log2-\frac54\log5\approx0.33488957.
\]

In order to recover a similar representation for $P_{\D}$, let $\varphi(z)=i(1+z)(1-z)^{-1}$ be the conformal map from $\D$ onto $\HH$, and consider the associated unitary map
\[
U_{\varphi}:L^2(\HH)\longrightarrow L^2(\D),
 \qquad  U_{\varphi}f(z)=\varphi'(z)\,(f\circ\varphi)(z).
\]
A straightforward computation involving conformal mappings gives the identity 
\[
P_{\D}f =U_{\varphi}BU^{-1}_{\varphi}f.
\]
With this observation at hand, and since $U_\varphi$ is unitary on $L^2$, Theorem~\ref{thm:main} for $p=2$ gives 
\begin{equation}\label{eq:discrepresentation}
 P_{\D}f=-\frac{2\log2}{c_0}\,
       \EE\bigl[e^{-2i\theta}U_{\varphi}L_{\RR}U_{\varphi}^{-1}f\bigr], \qquad f\in L^2(\D).
\end{equation}
Similarly, for the maximal Bergman projection $P^+_{\D}$, we instead
use $U_\varphi^+F=|\varphi'|(F\circ\varphi)$, which gives
the representation 
\[
P_{\D}^+ f=2\log2\,\EE[U_{\varphi}^+L_{\RR}(U_{\varphi}^+)^{-1}f], \qquad f\in L^2(\D).
\]

\paragraph{Outline of the proof.}
The Bergman projection and its maximal counterpart will be recovered by averaging the kernels of dyadic model operators associated with a sparse collection $\mathcal S_{\RR}$ of dyadic rectangles of ratio $2:1$. Below, we highlight two principal features of the construction.

First, the separation between $z$ and $\bar w$ bounds the contributing scales from below, allowing us to use indicators rather than cancellative Haar functions as building blocks.

Second, the unequal side lengths are needed to recover the analytic kernel. Averaging over translations and dilations produces a kernel homogeneous of degree $-2$. The unweighted rotation average then recovers the maximal Bergman kernel, while inserting the factor $e^{-2i\theta}$ extracts the angular component needed for the Bergman kernel. This last step takes inspiration from the rotational averaging of Dragi\v{c}evi\'c and Volberg \cite{DV}, see also \cite{DPV}. Any ratio $a:1$ with $a\neq1$ would do, whereas for squares the weighted rotation average vanishes by symmetry, see Remark~\ref{rem:rectangles}. Thus the cancellation enters only through the averaging procedure, while the model operators have nonnegative kernels.

\subsection{Applications to operator-weighted bounds}\label{sec:applications}
Let $\H$ be a separable Hilbert space with norm $|\cdot|$, and let $\LL(\H)$ denote the algebra of bounded linear operators on $\H$ normed by $\|\cdot\|$. By an operator weight $W$ on $\R^d$, we mean a function $W: \R^d \rightarrow \LL(\H)$ taking values almost everywhere in the positive invertible operators on $\H$, such that the scalar-valued functions $x\mapsto |W^{1/p}(x) e |^p$, $|W^{-1/p}(x) e |^{p'}$ are weights on $\R^d$ in the usual sense, that is, for each $e \in \H \setminus \{0\}$ they are locally integrable non-negative functions. Here $1<p<\infty$, and $p'=p/(p-1)$ denotes the H\"older conjugate exponent of $p$. The operator-weighted space $L^p(W)=L^p(\R^d,W)$ consists of the weakly locally integrable $\H$-valued functions $f$ on $\R^d$ satisfying
\[
\|f\|_{L^p(W)}^p=\int_{\R^d}\bigl|W(x)^{1/p}f(x)\bigr|^p\,dx< \infty .
\]

Let $\mathcal{S}$ be a sub-collection of a dyadic grid on $\R^d$, for example of the standard dyadic grid
$\DD$ or, in case $d=2$, the grid $\RR$ of the form \eqref{EQ:RRGRID}.

We say that the operator weight $W$ satisfies the $A_p$-condition on $\SS$, if
$$[W]_{A_p(\mathcal S)}=\sup_{Q\in\mathcal S} \|A_Q\|^p_{L^p(W)\to L^p(W)} < \infty,
$$
where the $A_Q$ are the averaging operators
\begin{equation}   \label{eq:av}
 A_{Q}: L^p(W) \rightarrow  L^p(W), \quad A_Q f=\one_{Q}\langle f\rangle_{Q}=\frac{\one_{Q}}{|Q|}\int_{Q}f\,dx.
\end{equation}
 Note that in case $p=2$, this agrees with the operator $A_2$-condition on a collection $\SS$ introduced in \cite{LP}. In case of finite-dimensional $\H$, it agrees with the matrix Muckenhoupt condition $A_p$, see \cite{volberg, roudenko}.

For $Q\in\mathcal S$, let $\operatorname{Ch}_{\mathcal S}(Q)$ denote the maximal elements of $\mathcal S$ strictly contained in $Q$. For $0<\gamma<1$, we say that $\mathcal S$ is $\gamma$-sparse if
\begin{equation}\label{eq:sparsechildren}
 \sum_{Q'\in\operatorname{Ch}_{\mathcal S}(Q)}|Q'|\le(1-\gamma)|Q|,
 \qquad Q \in\mathcal S.
\end{equation}
For scalar functions $\psi_Q,\varphi_Q$ supported in $Q$ with $|\psi_Q|, |\varphi_Q|\leq 1$, we consider the associated sparse operator
\[
 T_{\psi,\varphi}^{\mathcal S}f=\sum_{Q\in\mathcal S}\psi_Q\langle\varphi_Q f\rangle_Q .
\]
We define the exponent
\begin{equation}\label{eq:kappa}
 \kappa_p:=1+\frac1{p-1}-\frac1p .
\end{equation}
Our next result is a generalization of \cite[Theorem 2.1]{LP} to the setting of $L^p(W)$.

\begin{theorem}\label{prop:sparseLp}
Let $1<p<\infty$ and $0<\gamma<1$, and let $\mathcal S$ be a $\gamma$-sparse collection. Then there exists a constant $C_{p,\gamma}>0$, depending only on $p$ and $\gamma$, such that for every operator weight $W$ on $\R^d$,
\[
 \|T_{\psi,\varphi}^{\mathcal S}f\|_{L^p(W)}
 \le C_{p,\gamma}[W]_{A_p(\mathcal S)}^{\kappa_p}\|f\|_{L^p(W)},
 \qquad f\in C_c(\R^d;\H).
\]
In particular, the constant is independent of the dimension $d$ of the underlying space.
\end{theorem}

Finally, we combine the representation formula in Theorem \ref{thm:main} with the operator-weighted boundedness result Theorem \ref{prop:sparseLp}, in order to address operator-weighted Bergman projections. 
As before, we let $\HH$ denote the upper half plane in $\C$.
For a finite interval $I\subset\R$, the associated Carleson square $Q_I=I\times(0,|I|)$ is the square in $\HH$ with base $I$.
An operator weight $W$ on $\HH$ is said to be an operator B\'ekoll\'e--Bonami weight on $\HH$, if the averaging operators $A_{Q_I}$ are uniformly bounded on $L^p(W)$, that is,
\begin{equation}\label{eq:bb}
 [W]_{B_p}=\sup_{I\subset\mathbb R}
 \|A_{Q_I}\|_{L^p(W)\to L^p(W)}^p< \infty,
\end{equation}
where the supremum is taken over all finite intervals $I\subset \R$. In the scalar case, \eqref{eq:bb} is the classical characteristic
\[
 [w]_{B_p}=\sup_{I\subset\R}\langle w\rangle_{Q_I}\langle w^{-1/(p-1)}\rangle_{Q_I}^{p-1},
\]
and for $p=2$, it follows from \cite[Lemma 3.2 and Remark 3.3]{LP} that
\[
 [W]_{B_2}=\sup_{I\subset\R}\bigl\|\langle W\rangle_{Q_I}^{1/2}\langle W^{-1}\rangle_{Q_I}^{1/2}\bigr\|^2.
\]
Our result on operator-weighted bounds is now as follows.

\begin{theorem}\label{cor:weighted}
Let $1<p<\infty$ and let $W$ be an operator weight on $\HH$. Then the componentwise extensions of $B$ and $B^+$ to $\H$-valued functions satisfy the weighted bounds
\begin{equation}\label{eq:weighted}
 \max\bigl\{\|B\|_{L^p(W)\to L^p(W)},
            \|B^+\|_{L^p(W)\to L^p(W)}\bigr\}
       \le C_p[W]_{B_p}^{\kappa_p},
\end{equation}
where the constant $C_p>0$ depends only on $p$. In particular, the exponent equals $3/2$ for $p=2$.
\end{theorem}

Comments and remarks on our main results are now in order.

\paragraph{Comparison with previous results.}
Note that Theorem~\ref{cor:weighted} extends the main result of Aleman and Constantin \cite{AC} on the Bergman projection with operator-valued weights on $L^2$ to the weighted $L^p$ setting, for all $1<p<\infty$. In addition, it also covers the maximal Bergman projection $B^+$, which was not treated in \cite{AC}. In fact, \cite{AC} is what initiated our study of sharp operator-weighted bounds through sparse operators in \cite{LP}.

Quantitatively, Theorem~\ref{cor:weighted} improves the dependence on the B\'ekoll\'e--Bonami characteristic for $p=2$, giving the sharpest one to date, which in addition is independent of dimension. Indeed, the best dimension-independent exponent was $5/2$ in \cite{AC}, which, in the finite-dimensional matrix-weighted setting, was improved to $2$ by Huo and Wick \cite{HuoWick}, and subsequently to $3/2$ by the authors of the current paper in \cite{LP}. Moreover, the exponent $3/2$ was recently shown to be sharp for the Hilbert transform with matrix weights by Domelevo, Petermichl, Treil and Volberg \cite{DPTV}. We note that the recent work in \cite{TV25} suggests that the $3/2$-bound for dyadic sparse operators is sharp, and thus we also expect Theorem~\ref{cor:weighted} to be sharp for $p=2$.

For general $p$, the retrieved exponent $\kappa_p$ in \eqref{eq:kappa} actually coincides with the one obtained by Cruz-Uribe, Isralowitz and Moen \cite[Corollary 1.16]{CIM}, for Calder\'on--Zygmund operators with finite dimensional matrix weights. This exponent was recently shown to be sharp for the Hilbert transform by Jiao, Quan, Wu and Xie \cite{JQWX}, already for $2\times2$ matrix weights. Combined with the convex body domination of \cite{nptv17}, see also \cite[Lemma 5.3]{LP}, this shows that the exponent $\kappa_p$ in Theorem~\ref{prop:sparseLp} is best possible for every $1<p<\infty$.

\paragraph{Identities instead of inequalities.}
The approach presented here was guided by the observation that estimates in the matrix-weighted setting typically involve passing between different matrix norms, such as the operator norm and the trace norm. In each such passage, one picks up a dimensional constant, making the approach inaccessible in the framework of operator-valued weights in infinite dimensions. This led us to seek identities rather than inequalities, which come at no dimensional loss, but at the price of requiring an exact representation. This is precisely the role of Theorem~\ref{thm:main}, which gives an identity of the Bergman projection expressed as an average of sparse operators, and thus a dimension-free weighted bound for sparse operators transfers to the Bergman projection.

We note that Theorem~\ref{prop:sparseLp} and Theorem~\ref{cor:weighted} apply in the case of infinite-dimensional Hilbert spaces and thus stand in contrast to the behavior of general Calder\'on--Zygmund operators, since the Hilbert transform may be unbounded on $L^p(V)$ for operator-valued $A_p$ weights $V$ in infinite dimensions \cite{gptv, HLYY}. As noted in \cite{LP}, this means that in contrast to results of Nazarov, Petermichl, Treil, Volberg in the finite-dimensional case in \cite{nptv17}, sparse operators of the type considered in Theorem \ref{prop:sparseLp} cannot form suitable models for general Calder\'on--Zygmund operators in the infinite-dimensional setting. The Bergman projection, however, being an average of positive sparse operators, remains bounded on $L^p(W)$.

\paragraph{Weighted bounds for sparse operators.}
Observe that for the application of Theorem~\ref{cor:weighted}, it is crucial that the weighted bound for sparse operators on $L^p(W)$ in Theorem \ref{prop:sparseLp} only requires the weight condition on the sparse family. We note that Hyt\"onen, Li, Yang and Yuan \cite[Corollary 8.4]{HLYY} recently obtained bounds for sparse operators on operator-weighted $L^p$ spaces on general Banach spaces under a global $A_p$ condition. Their argument relies on a reverse H\"older inequality involving cubes outside the sparse collection. However, Muckenhoupt weights over sparse collections of sets, such as B\'ekoll\'e--Bonami weights, lack the self-improvement properties of global Muckenhoupt weights and do not in general satisfy a reverse H\"older inequality even in the scalar case, see e.g. \cite{apr19, borichev, duoandi16}. Hence the result of Hyt\"onen, Li, Yang and Yuan does not apply to our setting (although our operator $A_p$ condition is the same as that in \cite{HLYY}, if taken as a global condition on all dyadic cubes).

For $p=2$, Theorem~\ref{prop:sparseLp} was previously obtained by the authors in \cite[Theorem 2.1]{LP}, using the Cotlar--Stein almost orthogonality principle, a tool intrinsic to Hilbert spaces. The new ingredient enabling us to generalize the authors' previous result in \cite[Theorem 2.1]{LP} to $L^p(W)$ for $p\neq 2$ is an $L^p$ version of this principle, which replaces almost orthogonality by localization on nested sets, see Lemma~\ref{lem:cotlar}. Now since Lemma~\ref{lem:cotlar} only relies on localization and on pointwise estimates of the norm, which are available in $L^p(X)$ for any Banach space $X$, we also expect the methods of Section~\ref{sec:weighted} to extend to the general Banach space-valued setting. However, this lies outside the scope of the present note.

\paragraph{Organization of the paper.}The representation formula in Theorem~\ref{thm:main} is proved in Section~\ref{sec:representation}, while Theorem~\ref{prop:sparseLp} is proved in Section~\ref{sec:weighted}, where the main ingredient is the almost orthogonality principle in $L^p$, see Lemma~\ref{lem:cotlar}. Section~\ref{sec:proofbergman} combines the two in order to yield Theorem~\ref{cor:weighted}.

\section{The representation formula}\label{sec:representation}

\subsection{The average representation of kernels}

We first show that the Bergman kernel and the maximal Bergman kernel
on the upper half-plane,
\[
 K_B(z,w)=-\frac1{\pi(z-\bar w)^2},
 \qquad
 K_{B^+}(z,w)=\frac1{\pi|z-\bar w|^2},
\]
can be recovered by appropriately averaging the kernels of the
dyadic model operators in \eqref{eq:operator}, which are given by
\[
 K_{\RR}(z,w)
 :=\sum_{R\in\mathcal S_{\RR}}
       \frac{\one_R(z)\one_R(\bar w)}{|R|},
 \qquad z,w\in\HH.
\]
Throughout this section, the grids and the averaging measures are
those defined in Section~\ref{sec:intro}. More precisely, we shall prove the following.

\begin{prop}\label{PROP:rotation}
For every $z,w\in\HH$, we have
\begin{align}\label{eq:averagedkernels}
 \EE K_{\RR}(z,w)
   &=\frac1{2\pi\log2}\frac1{|z-\bar w|^2},
   \notag\\
 \EE\bigl[e^{-2i\theta}K_{\RR}(z,w)\bigr]
   &=\frac{c_0}{2\pi\log2}\frac1{(z-\bar w)^2},
\end{align}
where $c_0>0$ is given by \eqref{eq:constant}.
\end{prop}

As a first step, we fix the rotation parameter and average over the random translations and dilations. It will therefore be convenient to denote by $\EE_{\omega,r}$ the integration with respect to the measure $d(\beta\otimes\beta)(\omega)\,dr/(r\log2)$, with $\theta$ fixed.

\begin{lemma}\label{lem:scale}
For each fixed $\theta$, we have
\begin{equation}\label{eq:scaleaverage}
 \EE_{\omega,r}K_{\RR}(z,w)
 =\frac1{\log2}\int_0^\infty
 F\left(\frac{e^{-i\theta}(z-\bar w)}s\right)
 \frac{ds}{s^3},
\end{equation}
where
\[
 F(x+iy)=\frac12
 \left(1-\frac{|x|}{2}\right)_+(1-|y|)_+, \quad
 t_+=\max(t,0)
\]
and we note that
$$
 \int_{\mathbb C}F\,dA=1.
$$
\end{lemma}

\begin{proof}
Fix the parameters $r,\theta$ and a scale $s=r2^k$. Rotating coordinates
by $-\theta$, we put
\[
 p=e^{-i\theta}z,\qquad q=e^{-i\theta}\bar w,
 \qquad Q_s=[0,2s)\times[0,s).
\]
At this scale, the grid consists of the rectangles
\[
 t+(2sn_1,sn_2)+Q_s,\qquad (n_1,n_2)\in\mathbb Z^2,
\]
and it suffices to average the random shift $t$ over $Q_s$. We first compute the average contribution from this scale. Note that the rectangle $a+Q_s$ contains both $p$ and $q$ if and only if 
\[
 a\in(p-Q_s)\cap(q-Q_s).
\]
Writing $p-q=x+iy$, we observe that the projections of the two rectangles onto the real axis overlap in an interval of length $(2s-|x|)_+$, while their projections onto the imaginary axis overlap in an interval of length $(s-|y|)_+$. Hence
\[
 \bigl|(p-Q_s)\cap(q-Q_s)\bigr|
 =(2s-|x|)_+(s-|y|)_+.
\]

Next, we relate this area to the average over the grid. To this end, we write
$a=t+(2sn_1,sn_2)$, and note that as $t$ ranges over $Q_s$ and
$(n_1,n_2)$ ranges over $\mathbb Z^2$, the point $a$ covers the plane exactly once. Consequently, we obtain
\begin{align*}
 &\frac1{|Q_s|}
 \int_{Q_s}\sum_{(n_1,n_2)\in\mathbb Z^2}
 \frac{
 \one_{t+(2sn_1,sn_2)+Q_s}(p)
 \one_{t+(2sn_1,sn_2)+Q_s}(q)}
 {|Q_s|}\,dA(t)\\
 &\qquad=
 \frac1{|Q_s|^2}
 \int_{\mathbb C}
 \one_{a+Q_s}(p)\one_{a+Q_s}(q)\,dA(a)\\
 &\qquad=
 \frac{(2s-|x|)_+(s-|y|)_+}{4s^4}
 =\frac1{s^2}F\left(\frac{p-q}{s}\right).
\end{align*}
Here, the first factor $1/|Q_s|$ arises from averaging over the uniform shift, while the second one stems from the definition of the kernel. Here we also used that every rectangle in $\RR$ containing both $z$ and $\bar w$ necessarily belongs to $\mathcal S_\RR$.

It remains to sum over the scales and integrate in $r$. By Tonelli's theorem, we have
\[
 \EE_{\omega,r}K_{\RR}(z,w)
 =\frac1{\log2}
 \sum_{k\in\mathbb Z}\int_1^2
 F\left(\frac{e^{-i\theta}(z-\bar w)}{r2^k}\right)
 \frac{dr}{r(r2^k)^2},
\]
and for each $k$, the substitution $s=r2^k$ yields
\[
 \int_1^2
 F\left(\frac{e^{-i\theta}(z-\bar w)}{r2^k}\right)
 \frac{dr}{r(r2^k)^2}
 =
 \int_{2^k}^{2^{k+1}}
 F\left(\frac{e^{-i\theta}(z-\bar w)}s\right)
 \frac{ds}{s^3}.
\]
Since the intervals $[2^k,2^{k+1})$ form a partition of $(0,\infty)$, summing over $k$ proves
\eqref{eq:scaleaverage}.
\end{proof}

\begin{remark}\label{rem:carleson}
We remark that the computation in Lemma~\ref{lem:scale} was essentially carried out earlier by the first author for the Carleson squares $Q_I=I\times(0,|I|)$ used in \cite{PR}, averaged over translations and dilations of the one-dimensional grids $\Dy^{\omega,r}$. Since these squares are attached to the boundary, we have the identity
\[
 \one_{Q_I}(z)\one_{Q_I}(w)
 =\one_I(x)\one_I(u)\,
  \one_{\{|I|>\max(y,v)\}}, \qquad z=x+iy, \quad w=u+iv.
\]
Using this, the above argument then leads to
\[
\EE_{\omega,r}\sum_{I\in\Dy^{\omega,r}}\frac{\one_{Q_I}(z)\one_{Q_I}(w)}{|Q_I|}
 =\frac1{\log2}\int_{\max(y,v)}^\infty\Bigl(1-\frac{|x-u|}{s}\Bigr)_+\frac{ds}{s^3}.
\]
Note that this average depends on the heights through $\max(y,v)$, rather than through $y+v=\Im(z-\bar w)$, hence cannot recover the maximal Bergman kernel. The remedy is that the collection $\mathcal S_\RR$ reflects the input and allows the rectangles to translate freely across the boundary, which makes their averaged overlap depend on $z-\bar w$.
\end{remark}

We may now turn our attention to the proof of the main proposition.

\begin{proof}[Proof of Proposition~\ref{PROP:rotation}]
Write $z-\bar w=\rho e^{i\alpha}$. Invoking
Lemma~\ref{lem:scale}, followed by the substitutions
$u=\rho/s$ and $\phi=\alpha-\theta$, we obtain by the Fubini--Tonelli theorem that
\begin{align*}
 \EE K_{\RR}(z,w)
 &=
 \frac1{2\pi\log2}
 \int_0^{2\pi}\int_0^\infty
 F\left(\frac{\rho e^{i(\alpha-\theta)}}s\right)
 \frac{ds}{s^3}\,d\theta\\
 &=
 \frac1{2\pi\log2\,\rho^2}
 \int_0^{2\pi}\int_0^\infty
 F(ue^{i\phi})\,u\,du\,d\phi\\
 &=
 \frac1{2\pi\log2\,\rho^2}
 \int_{\mathbb R^2}F\,dA
 =
 \frac{1}{2\pi\log2} \frac{1}{|z-\bar w|^2}.
\end{align*}
 Since this average is finite and
$|e^{-2i\theta}|=1$, the weighted average is
integrable. The same substitutions argument also gives
\begin{align*}
 \EE\bigl[e^{-2i\theta}K_{\RR}(z,w)\bigr]
 &=
 \frac1{2\pi\log2}
 \int_0^{2\pi}\int_0^\infty
 e^{-2i\theta}
 F\left(\frac{\rho e^{i(\alpha-\theta)}}s\right)
 \frac{ds}{s^3}\,d\theta\\
 &=
 \frac{e^{-2i\alpha}}{2\pi\log2\,\rho^2}
 \int_0^{2\pi}\int_0^\infty
 F(ue^{i\phi})e^{2i\phi}\,u\,du\,d\phi\\
 &=
 \frac1{2\pi\log2}\frac{1}{(z-\bar w)^2}
 \int_{\mathbb R^2}
 F(x+iy)\frac{(x+iy)^2}{x^2+y^2}\,dx\,dy.
\end{align*}
Now since $F(x+iy)xy/(x^2+y^2)$ is odd in $x$, the imaginary part of the last integral is zero,
and thus we are only left with the real part, which we may simplify according to
\begin{align*}
 \int_{\mathbb R^2}
 F(x+iy)\frac{x^2-y^2}{x^2+y^2}\,dx\,dy
 &=
 2\int_0^2\int_0^1
 \left(1-\frac x2\right)(1-y)
 \frac{x^2-y^2}{x^2+y^2}\,dy\,dx\\
 &=
 4\int_0^1\int_0^1
 (1-u)(1-v)
 \frac{4u^2-v^2}{4u^2+v^2}\,dv\,du
 =c_0.
\end{align*}
It remains to prove that $c_0>0$. To this end, note that by symmetry
\[
 \int_0^1\int_0^1
 (1-u)(1-v)\frac{u^2-v^2}{u^2+v^2}\,dv\,du=0.
\]
Therefore, subtracting four times this integral from the formula for $c_0$, we obtain
\[
 c_0
 =
 24\int_0^1\int_0^1
 \frac{(1-u)(1-v)u^2v^2}
      {(4u^2+v^2)(u^2+v^2)}\,dv\,du
 >0,
\]
since the integrand is positive.
\end{proof}

\begin{remark}\label{rem:rectangles}
Note that the above computation actually justifies why rectangles are needed to retrieve the Bergman kernel. Indeed, if we only worked with dyadic grid of squares, then the function $F$ in Lemma~\ref{lem:scale} would instead be
\[
 F(x+iy)=(1-|x|)_+(1-|y|)_+,
\]
which is invariant under a quarter-turn, whereas the angular factor changes sign, and hence by symmetry
\[
 \int_{\mathbb C}F(\eta)\frac{\eta^2}{|\eta|^2}\,dA(\eta)=0.
\]
The point is that rectangles with different side lengths break this symmetry. To see this, observe that for rectangles with side ratio $a:1$, a similar calculation involving the same subtraction as above gives
\[
 c_0(a)=4\int_0^1\!\!\int_0^1(1-u)(1-v)\frac{a^2u^2-v^2}{a^2u^2+v^2}\,du\,dv
 =8(a^2-1)\int_0^1\!\!\int_0^1\frac{(1-u)(1-v)u^2v^2}{(a^2u^2+v^2)(u^2+v^2)}\,du\,dv,
\]
which vanishes only for $a=1$. However, we point out that the average still recovers the maximal Bergman kernel, even if one uses squares instead of rectangles. 
\end{remark}

\subsection{Proof of the main result}

To pass from the kernel identities to operator identities
on $L^p(\HH)$, we need that the dyadic model operators are uniformly bounded. This is where the role of sparsity, with uniformly bounded constants, comes into play.

\begin{lemma}\label{lem:sparse}
For any grid $\RR$ of the form \eqref{EQ:RRGRID}, the subcollection $\mathcal S_{\RR}$ is $1/4$-sparse. More precisely, for every $R\in\mathcal S_\RR$, the elements of $\mathcal S_\RR$ strictly contained in $R$ lie in the dyadic children of $R$ which belong to $\mathcal S_\RR$, and
\[
 \sum_{R'\in\operatorname{Ch}_{\mathcal S_\RR}(R)}|R'|\le\frac34|R|.
\]
\end{lemma}

\begin{proof}
A rectangle belongs to $\mathcal S_{\RR}$ if and only if the real axis meets its interior. Since the real axis meets the interiors of at most three of the four dyadic children of a rectangle, at least one child of every $R\in\mathcal S_{\RR}$
does not belong to $\mathcal S_{\RR}$. Thus the set
\[
 E_R:=R\setminus
 \bigcup_{\substack{R'\text{ a dyadic child of }R\\
                   R'\in\mathcal S_{\RR}}}R'
\]
satisfies $|E_R|\geq|R|/4$. To see that these sets are pairwise disjoint, recall that any two rectangles in the same dyadic grid are either disjoint or nested. If $Q,R\in\mathcal S_{\RR}$ and $Q\subsetneq R$, then the dyadic child of $R$ containing $Q$ also meets both half-planes in positive area. This child is therefore
removed in the definition of $E_R$, giving
$E_R\cap Q=\varnothing$, and hence $E_R\cap E_Q=\varnothing$. This observation also establishes the second assertion.
\end{proof}

\begin{proof}[Proof of Theorem~\ref{thm:main}]

We first assume that $f$ is a continuous compactly supported function in $\HH$. For each fixed $z\in\HH$, an application of Proposition~\ref{PROP:rotation} and Tonelli's theorem gives
\[
 \EE\int_{\HH}K_{\RR}(z,w)|f(w)|\,dA(w)
 =
 \frac1{2\pi\log2}
 \int_{\HH}\frac{|f(w)|}{|z-\bar w|^2}\,dA(w)
 <\infty.
\]
This implies that we may interchange the expectation and the area integral, even when the factor $e^{-2i\theta}$ is present. This yields
\begin{align*}
 \EE L_{\RR}f(z)
 &=
 \int_{\HH}\EE K_{\RR}(z,w)f(w)\,dA(w)
 =\frac1{2\log2} B^+f(z),\\
 \EE\bigl[e^{-2i\theta}L_{\RR}f(z)\bigr]
 &=
 \int_{\HH}
 \EE\bigl[e^{-2i\theta}K_{\RR}(z,w)\bigr]f(w)\,dA(w)
 =-\frac{c_0}{2\log2}Bf(z),
\end{align*}
hence the pointwise identities hold for well-behaved functions $f$.

To extend the identities to $L^p(\HH)$, we first observe that for each $\RR = \RR^{\omega, r, \theta}$, the associated operator $L_\RR f$ is dominated by a sparse operator. Indeed, if $Jf(\zeta)=f(\bar\zeta)$ for $\Im\zeta<0$ and $Jf(\zeta)=0$ otherwise, then it readily follows that
\[
 |L_\RR f|\le\sum_{R\in\mathcal S_\RR}\langle|Jf|\rangle_R\one_R \quad\text{on }\HH .
\]
According to Lemma~\ref{lem:sparse} and the boundedness of sparse operators on $L^p(\HH)$ (cf.~\cite{LN}), this yields
\[
 \|L_{\RR}f\|_{L^p}\lesssim\|f\|_{L^p}
\]
uniformly in $\omega,r,\theta$. Following an argument similar to \cite{Hyt08}, we see that both averages in \eqref{eq:representation} may be understood as Bochner integrals with values in the separable Banach space $L^p(\HH)$. Furthermore, Pettis' theorem also reduces the measurability of the map $(\omega,r,\theta)\mapsto L_\RR f$ to its weak measurability, that is, to the measurability of the scalar pairings $\langle L_\RR f,g\rangle$, see \cite[Section~1.1]{HNVW}, which follows from Tonelli's theorem. These observations in conjunction with the uniform bound show that both integrals exist and define bounded operators on $L^p(\HH)$. 

At last, applying Fubini's theorem and the pointwise identities above with $f,g\in C_c(\HH)$, we get
\[
 \bigl\langle\EE[L_\RR f],g\bigr\rangle=\tfrac1{2\log2}\langle B^+f,g\rangle,
 \qquad
 \bigl\langle\EE[e^{-2i\theta}L_\RR f],g\bigr\rangle=-\tfrac{c_0}{2\log2}\langle Bf,g\rangle .
\]
Since $C_c(\HH)$ is dense in $L^p(\HH)$, the identities extend to every $f\in L^p(\HH)$. 
\end{proof}
We remark that the above argument also remains true for functions $f,g$ taking values in a separable Hilbert space $\H$.

\section{Weighted $L^p$ bounds for sparse operators}\label{sec:weighted}

In this section, we will prove Theorem~\ref{prop:sparseLp}, enabling us in particular to estimate the sparse operators appearing in the representations
\eqref{eq:representation} of the Bergman projection and its maximal counterpart in an operator-weighted setting. The new ingredient of the proof is an $L^p$ version of the Cotlar--Stein almost orthogonality principle for well-localized operators, Lemma~\ref{lem:cotlar}, which replaces its Hilbert space version \cite[Lemma 3.1]{LP} and may be of independent interest.

The rest of the argument is close to \cite{LP}, with Theorem \ref{prop:sparseLp} being proved by the stopping-time argument of \cite{LP}. We use the notation of Section~\ref{sec:applications}, and refer to the elements of the dyadic grid as cubes.

\subsection{An \texorpdfstring{$L^p$}{Lp} almost orthogonality principle}\label{sec:cotlar}

The Cotlar--Stein almost orthogonality principle, see \cite[Lemma 3.1]{LP}, bounds a sum of operators on a Hilbert space through norm estimates of products of the operators with their adjoints, and thereby relies crucially on the Hilbert space structure. In the setting of $L^p(W)$, we shall instead derive an almost orthogonality principle for operators which are localized on a decreasing sequence of sets.

\begin{lemma}[Almost orthogonality in $L^p$]\label{lem:cotlar}
Let $1<p<\infty$ and let $W$ be an operator weight on $\R^d$. Suppose that $\{T_n\}_{n\geq 0}$ is a family of bounded linear operators on $L^p(W)$ satisfying $T_n=\one_{\Omega_n}T_n\one_{\Omega_n}$, for some decreasing collection of measurable sets $\{\Omega_n\}_{n\geq 0}$ with $\bigcap_n\Omega_n$ of Lebesgue measure zero. Furthermore, assume there exist constants $A,\alpha,\beta>0$ such that
\begin{equation}\label{eq:cotlarhyp}
 \|\one_{\Omega_{n+k}}T_n\|_{L^p(W)\to L^p(W)}\le Ae^{-\alpha k},
 \qquad
 \|T_n\one_{\Omega_{n+k}}\|_{L^p(W)\to L^p(W)}\le Ae^{-\beta k},
 \qquad n,k\ge0.
\end{equation}
Then $\sum_nT_n$ converges in the strong operator topology on $L^p(W)$, and
\[
 \Bigl\|\sum_{n\ge0}T_n\Bigr\|_{L^p(W)\to L^p(W)}\le CA(1+\alpha^{-1})^{1/p'}(1+\beta^{-1})^{1/p},
\]
where $C>0$ is an absolute constant.
\end{lemma}

A different $L^p$ version of the Cotlar--Stein principle, adapted to stopping times, appears in the work of Katz and Pereyra \cite[Lemma 8]{KP}.

\begin{proof}
Throughout the proof, all operator norms are taken on $L^p(W)$. We note that it suffices to prove
\begin{equation}\label{eq:cotlarsum}
 \Bigl\|\sum_{M\le n\le N}T_n\Bigr\|\lesssim A(1+\alpha^{-1})^{1/p'}(1+\beta^{-1})^{1/p},
 \qquad 0\le M\le N.
\end{equation}
Indeed, since $T_n=T_n\one_{\Omega_M}$ for $n\ge M$, \eqref{eq:cotlarsum} gives
\[
 \Bigl\|\sum_{M\le n\le N}T_nf\Bigr\|_{L^p(W)}\lesssim A(1+\alpha^{-1})^{1/p'}(1+\beta^{-1})^{1/p}\,\|\one_{\Omega_M}f\|_{L^p(W)}\longrightarrow0,
 \qquad M\to\infty,
\]
by dominated convergence. Hence the partial sums of $\sum_nT_nf$ form a Cauchy sequence in $L^p(W)$, and the limit satisfies the same bound.

To this end, let $\ell=\lceil\alpha^{-1}\rceil$ and $m=\lceil\beta^{-1}\rceil$, and put
\[
 E_{n,k}=\Omega_{n+k\ell}\setminus\Omega_{n+(k+1)\ell},
 \qquad
 F_{n,j}=\Omega_{n+jm}\setminus\Omega_{n+(j+1)m},
 \qquad n,j,k\ge0.
\]
Note that since the sets $\Omega_n$ are decreasing, their sums over $n$ telescope, and
\begin{equation}\label{eq:overlap}
\begin{aligned}
 \sum_{n\ge0}\one_{E_{n,k}}&=\sum_{n\ge0}\bigl(\one_{\Omega_{n+k\ell}}-\one_{\Omega_{n+(k+1)\ell}}\bigr)\le\one_{\Omega_{k\ell}}+\dots+\one_{\Omega_{k\ell+\ell-1}}\le\ell,\\
 \sum_{n\ge0}\one_{F_{n,j}}&=\sum_{n\ge0}\bigl(\one_{\Omega_{n+jm}}-\one_{\Omega_{n+(j+1)m}}\bigr)\le\one_{\Omega_{jm}}+\dots+\one_{\Omega_{jm+m-1}}\le m.
\end{aligned}
\end{equation}
Furthermore, using the containments $E_{n,k}\subseteq\Omega_{n+k\ell}$ and $F_{n,j}\subseteq\Omega_{n+jm}$, and that $\alpha\ell\ge1$ and $\beta m\ge1$, in conjunction with the hypotheses \eqref{eq:cotlarhyp}, we get
\begin{equation}\label{eq:cotlardecay}
 \|\one_{E_{n,k}}T_n\one_{F_{n,j}}\|
 \le\min\bigl\{\|\one_{\Omega_{n+k\ell}}T_n\|,\|T_n\one_{\Omega_{n+jm}}\|\bigr\}
 \le A\min\{e^{-\alpha\ell k},e^{-\beta mj}\}
 \le Ae^{-\max\{j,k\}}.
\end{equation}

Let $f\in L^p(W)$ and $0\le M\le N$. Since $\one_{\Omega_n}=\sum_k\one_{E_{n,k}}=\sum_j\one_{F_{n,j}}$ almost everywhere, we have
\[
 \sum_{M\le n\le N}T_nf=\sum_{j,k\ge0}\ \sum_{M\le n\le N}\one_{E_{n,k}}T_n\one_{F_{n,j}}f .
\]
Fix $j,k\ge0$, and note that according to \eqref{eq:overlap}, at most $\ell$ of the functions $\one_{E_{n,k}}T_n\one_{F_{n,j}}f$ are nonzero at each point. Hence, invoking H\"older's inequality together with \eqref{eq:overlap} and \eqref{eq:cotlardecay}, we obtain
\begin{align*}
 \Bigl\|\sum_{M\le n\le N}\one_{E_{n,k}}T_n\one_{F_{n,j}}f\Bigr\|_{L^p(W)}^p
 &\le\ell^{p-1}\sum_n\|\one_{E_{n,k}}T_n\one_{F_{n,j}}f\|_{L^p(W)}^p\\
 &\le\ell^{p-1}A^pe^{-p\max\{j,k\}}\sum_n\|\one_{F_{n,j}}f\|_{L^p(W)}^p\\
 &\le\ell^{p-1}m\,A^pe^{-p\max\{j,k\}}\|f\|_{L^p(W)}^p .
\end{align*}
It remains to sum over $j,k\ge0$, which yields
\[
 \Bigl\|\sum_{M\le n\le N}T_n\Bigr\|\le\ell^{1/p'}m^{1/p}A\sum_{j,k\ge0}e^{-\max\{j,k\}}\lesssim A(1+\alpha^{-1})^{1/p'}(1+\beta^{-1})^{1/p},
\]
thus proving \eqref{eq:cotlarsum}.
\end{proof}

\subsection{Weighted \texorpdfstring{$L^p$}{Lp} bounds for sparse operators}\label{sec:proofsparse}

We are now ready to prove Theorem \ref{prop:sparseLp}.
 The proof requires three ingredients, which are essentially minor modifications of \cite{LP}. First, we impose an upper truncation on the sparse collection, so that every cube or rectangle in the sparse collection is contained in a maximal one. Second, we decompose the truncated collection into stopping-time families as in \cite[Section 3.2]{LP}, a construction which becomes simpler thanks to the truncation. Third, we use the $L^p$ versions of the scalar weight lemmas \cite[Lemmas 3.4 and 3.5]{LP}.

\paragraph{Upper truncation of sparse collections.} For $N\in\mathbb Z$, we consider the truncated collections
\[
 \mathcal S^N=\bigl\{Q \in\mathcal S:\ Q \text{ has side lengths at most } 2^N\}.
\]
Now, $\mathcal S^N$ is still a $\gamma$-sparse collection, satisfies
\[
 [W]_{A_p(\mathcal S^N)}\le[W]_{A_p(\mathcal S)},
\]
but has the added important feature that every element of $\mathcal S^N$ is contained in a maximal one.

We now check that the associated truncated sparse operators converge to $T_{\psi,\varphi}^{\mathcal S}$. To this end, fix an arbitrary $f\in C_c(\R^d;\H)$, and note that since $|\psi_Q|,|\varphi_Q|\le1$, we have
\[
 \sum_{Q\in\mathcal S}|\psi_Q\langle\varphi_Qf\rangle_Q|
 \le\sum_{Q\in\mathcal S}\one_Q\langle|f|\rangle_Q.
\]
The right-hand side is a scalar-valued sparse operator applied to $|f|$, which is bounded on $L^p(\R^d)$ (cf.~\cite{LN}). In particular, it follows that the left-hand side is finite almost everywhere, hence for almost every $x$, the difference $T_{\psi,\varphi}^{\mathcal S}f(x)-T_{\psi,\varphi}^{\mathcal S^N}f(x)$ is the tail of an absolutely convergent series, which tends to $0$ as $N\to\infty$. Fatou's lemma then gives
\[
 \|T_{\psi,\varphi}^{\mathcal S}f\|_{L^p(W)}\le\liminf_{N\to\infty}\|T_{\psi,\varphi}^{\mathcal S^N}f\|_{L^p(W)} .
\]
Therefore, it suffices to prove Theorem~\ref{prop:sparseLp} for subcollections of the form $\mathcal S^N$, that is, we may from now on assume that every element of $\mathcal S$ is contained in a maximal one.

\paragraph{Stopping times.} We retain the stopping-time construction from our previous work \cite[Section 3.2]{LP}, which simplifies since every element of $\mathcal S$ is now contained in a maximal one. More precisely, for each $Q\in\mathcal S$, we define the generations of $Q$ recursively by
\[
 \mathcal J^0(Q)=\{Q\},
 \qquad
 \mathcal J^{k+1}(Q)=\bigcup_{Q'\in\mathcal J^k(Q)}\operatorname{Ch}_{\mathcal S}(Q'),
 \qquad k\ge0.
\]
Moreover, denoting by $\mathcal J^0$ the collection of maximal elements of $\mathcal S$, we put
\[
 \mathcal J^n=\bigcup_{Q\in\mathcal J^0}\mathcal J^n(Q),
 \qquad n\ge0.
\]
Note that each $\mathcal J^n$ consists of pairwise disjoint elements, and that $\mathcal S=\bigcup_n\mathcal J^n$. 
Iterating the sparseness condition on $\mathcal{S}$ in \eqref{eq:sparsechildren}, we obtain an exponential decay of the generations, as in \cite[Equation (13)]{LP}
\begin{equation}\label{eq:generationdecay}
 \sum_{Q'\in\mathcal J^k(Q)}|Q'|\le(1-\gamma)^k|Q|,
 \qquad Q\in\mathcal S,\quad k\ge0.
\end{equation}
With this at hand, we now decompose the sparse operator as
\begin{equation}\label{eq:stoppingdecomp}
 T_{\psi,\varphi}^{\mathcal S}=\sum_{n\ge0}T_n,
 \qquad
 T_nf=\sum_{Q\in\mathcal J^n}\psi_Q\langle\varphi_Qf\rangle_Q .
\end{equation}
Now set
\[
 \Omega_n:=\bigcup_{Q\in\mathcal J^n}Q,
 \qquad n\ge0,
\]
and note that the sets $\Omega_n$ are decreasing, and that the following statements hold:
\begin{equation}\label{eq:layers}
T_n=\one_{\Omega_n}T_n\one_{\Omega_n}, \qquad 
 Q\cap\Omega_{n+k}=\bigcup_{Q'\in\mathcal J^k(Q)}Q',
 \qquad Q\in\mathcal J^n,\quad k\ge0.
\end{equation}
In particular, combining \eqref{eq:generationdecay} with \eqref{eq:layers}, we get $|Q\cap\Omega_n|\le(1-\gamma)^n|Q|$ for every $Q\in\mathcal J^0$, and thus $\bigcap_n\Omega_n$ has Lebesgue measure zero.

\begin{lemma}\label{lem:portion}
Let $Q\in\mathcal S$, let $e\in\H \setminus\{0\}$, and put $w_e=|W^{1/p}e|^p$. Then
\[
 \langle w_e\rangle_Q\langle w_e^{-1/(p-1)}\rangle_Q^{p-1}\le[W]_{A_p(\mathcal S)} .
\]
Moreover, if $F\subseteq Q$ is measurable with $|F|\le(1-\gamma)|Q|$, then
\begin{equation}\label{eq:portion}
 \int_Fw_e\,dx\le\exp\Bigl(-\frac{\gamma^p}{[W]_{A_p(\mathcal S)}}\Bigr)\int_Q w_e\,dx.
\end{equation}
\end{lemma}

\begin{proof}
Only simple adaptations of Lemma 3.4 and Lemma 3.5 in \cite{LP} are needed, with H\"older's inequality in place of the Cauchy--Schwarz inequality. For the first assertion, note that $\|he\|_{L^p(W)}=\|h\|_{L^p(w_e)}$ and $A_Q(he)=(A_Qh)e$ for scalar $h$, and that the left-hand side is the $p$-th power of the norm of $A_Q$ on $L^p(w_e)$. For the second assertion, put $E=Q\setminus F$, so that $|E|\ge\gamma|Q|$. Then H\"older's inequality, followed by the first assertion, gives
\[
 \gamma^p|Q|^p\le|E|^p
 \le\Bigl(\int_Ew_e\Bigr)\Bigl(\int_Qw_e^{-1/(p-1)}\Bigr)^{p-1}
 \le[W]_{A_p(\mathcal S)}|Q|^p\,\frac{\int_Ew_e}{\int_Qw_e}= [W]_{A_p(\mathcal S)}|Q|^p\left(1-\frac{\int_Fw_e}{\int_Qw_e}\right).
\]
The claim follows by solving for $\int_Fw_e$, and then using the elementary inequality $1-t\le e^{-t}$. 
\end{proof}

\begin{proof}[Proof of Theorem~\ref{prop:sparseLp}] 
\step{Step 1. Reduction to Lemma~\ref{lem:cotlar}.} For brevity, we write $[W]=[W]_{A_p(\mathcal S)}$. Recall that the operators $T_n$ in \eqref{eq:stoppingdecomp} satisfy $T_n=\one_{\Omega_n}T_n\one_{\Omega_n}$, where the sets $\Omega_n$ are decreasing and $\bigcap_n\Omega_n$ has Lebesgue measure zero. In view of Lemma~\ref{lem:cotlar}, it therefore suffices to establish the decay estimates
\begin{equation}\label{eq:twodecays}
 \|\one_{\Omega_{n+k}}T_n\|\le[W]^{1/p}e^{-\alpha k},
 \qquad
 \|T_n\one_{\Omega_{n+k}}\|\le[W]^{1/p}e^{-\beta k},
 \qquad n,k\ge0,
\end{equation}
where all operator norms are taken on $L^p(W)$, and
\begin{equation}\label{eq:cotlarparams}
 \alpha=\frac{\gamma^p}{p[W]},
 \qquad
 \beta=\frac{\gamma^{p'}}{p'[W]^{1/(p-1)}} .
\end{equation}
Indeed, given \eqref{eq:twodecays}, Lemma~\ref{lem:cotlar} with $A=[W]^{1/p}$ and the parameters \eqref{eq:cotlarparams} yields
\[
 \|T_{\psi,\varphi}^{\mathcal S}\|_{L^p(W)\to L^p(W)}
 \lesssim[W]^{1/p}\Bigl(1+\frac{p[W]}{\gamma^p}\Bigr)^{1/p'}\Bigl(1+\frac{p'[W]^{1/(p-1)}}{\gamma^{p'}}\Bigr)^{1/p}
 \le C_{p,\gamma}[W]^{\kappa_p}.
\]
In the last step, we used that $[W]\ge1$, and the fact that the implicit constant from Lemma~\ref{lem:cotlar} is absolute, hence $C_{p,\gamma}$ depends only on $p$ and $\gamma$.

\step{Step 2. The estimate for $\one_{\Omega_{n+k}}T_n$.} Let $e\in\H\setminus\{0\}$ and $Q\in\mathcal S$. By \eqref{eq:sparsechildren}, the set $F=\bigcup\operatorname{Ch}_{\mathcal S}(Q)$ satisfies $|F|\le(1-\gamma)|Q|$. Hence \eqref{eq:portion} applies, and iterating it along $\mathcal J^1(Q),\mathcal J^2(Q),\dots$, we obtain
\begin{equation}\label{eq:decay}
 \sum_{Q'\in\mathcal J^k(Q)}\int_{Q'}|W^{1/p}e|^p\,dx\le e^{-\gamma^pk/[W]}\int_Q|W^{1/p}e|^p\,dx,
 \qquad k\ge0 .
\end{equation}
Now let $f\in L^p(W)$, and put $e_Q=\langle\varphi_Qf\rangle_Q$ for $Q\in\mathcal J^n$. Since the elements of $\mathcal J^n$ are disjoint and $|\psi_Q|\le1$, we may invoke \eqref{eq:layers} together with \eqref{eq:decay}, and the definition of $[W]$, to obtain
\begin{align*}
 \|\one_{\Omega_{n+k}}T_nf\|_{L^p(W)}^p
 &\le\sum_{Q\in\mathcal J^n}\ \sum_{Q'\in\mathcal J^k(Q)}\int_{Q'}|W^{1/p}e_Q|^p\,dx
 \le e^{-\gamma^pk/[W]}\sum_{Q\in\mathcal J^n}\|A_Q(\varphi_Qf)\|_{L^p(W)}^p\\
 &\le e^{-\gamma^pk/[W]}[W]\sum_{Q\in\mathcal J^n}\|\one_Qf\|_{L^p(W)}^p
 \le e^{-\gamma^pk/[W]}[W]\,\|f\|_{L^p(W)}^p .
\end{align*}
Taking $p$th roots yields the first estimate in \eqref{eq:twodecays}.

\step{Step 3. The estimate for $T_n\one_{\Omega_{n+k}}$.} Here we argue by duality. Recall that under the unweighted pairing, the dual of $L^p(W)$ is $L^{p'}(W')$ with $W'=W^{-p'/p}$, and note that the adjoint
\[
 T_n^*g=\sum_{Q\in\mathcal J^n}\overline{\varphi_Q}\langle\overline{\psi_Q}g\rangle_Q
\]
has the same form as $T_n$. Moreover, since each $A_Q$ is its own adjoint, we have $[W']_{A_{p'}(\mathcal S)}=[W]^{1/(p-1)}$. Hence Step~2, applied to $T_n^*$ on $L^{p'}(W')$, yields
\[
 \|T_n\one_{\Omega_{n+k}}\|
 =\|\one_{\Omega_{n+k}}T_n^*\|_{L^{p'}(W')\to L^{p'}(W')}
 \le[W']_{A_{p'}(\mathcal S)}^{1/p'}\exp\Bigl(-\frac{\gamma^{p'}k}{p'[W']_{A_{p'}(\mathcal S)}}\Bigr)
 =[W]^{1/p}e^{-\beta k}.
\]
This gives the second estimate in \eqref{eq:twodecays}, and thus completes the proof.
\end{proof}

\section{Weighted \texorpdfstring{$L^p$}{Lp} bounds for the Bergman projection}\label{sec:proofbergman}   \label{sec:4}
This section is devoted to the proof of Theorem~\ref{cor:weighted}, namely the boundedness of the Bergman projection and its maximal counterpart on operator-weighted $L^p$ spaces.  We apply Theorem \ref{prop:sparseLp}, restricting our attention to grids $\RR$ of the form \eqref{EQ:RRGRID} and area measure on $\C$. 

Our key estimate for the proof, to be derived from Theorem \ref{prop:sparseLp}, is
\begin{equation}\label{eq:uniformweighted}
 \|L_{\RR}f\|_{L^p(W)}\le C_p[W]_{B_p}^{\kappa_p}\|f\|_{L^p(W)},
\end{equation}


Given this estimate uniformly for all grids  $\RR$ of the form \eqref{EQ:RRGRID}, we can then apply
 the pointwise representation in Theorem~\ref{thm:main} componentwise, together with Minkowski's inequality, to obtain
\[
 \max\bigl\{\|Bf\|_{L^p(W)},\|B^+f\|_{L^p(W)}\bigr\}
 \lesssim\EE\|L_\RR f\|_{L^p(W)},
 \qquad f\in C_c(\HH;\H).
\]
Hence Theorem~\ref{cor:weighted} follows by a standard density argument, once we have proven the estimate \eqref{eq:uniformweighted}
uniformly over all grids.

To this end, we first compare the B\'ekoll\'e--Bonami characteristic $[W]_{B_p}$ with the restricted $A_p$-characteristic of its even extension.

\begin{lemma}\label{lem:extension}
Let $W$ be a B\'ekoll\'e--Bonami operator weight on $\HH$, and let $W_0(x+iy)=W(x+i|y|)$ be its even extension to $\C$. Then, for every grid $\RR$ of the form \eqref{EQ:RRGRID},
\[
 [W_0]_{A_p(\mathcal S_\RR)}\le C_p[W]_{B_p},
\]
where $C_p$ is a constant depending only on $p$.
\end{lemma}

\begin{proof}
Fix an arbitrary $R\in\mathcal S_\RR$, and note that since $R$ meets $\R$, we can find a  Carleson square $Q_I$ with $|Q_I|\lesssim|R|$ which contains both $R\cap\HH$ and its reflection $\bar R\cap\HH$. Given a function $F\in L^p(W_0)$, we set 
\[
F_+(z)=\one_{R\cap\HH}(z)F(z), \qquad  F_-(z)=\one_{\bar R\cap\HH}(z)F(\bar z), \qquad  z\in\HH.
\]
Since $W_0$ is even, it clearly follows that $\|F_\pm\|_{L^p(W)}\le\|F\|_{L^p(W_0)}$, and that
\[
 \|A_RF\|_{L^p(W_0)}^p
 =\int_{R\cap\HH}|W^{1/p}\langle F\rangle_R|^p\,dA+\int_{\bar R\cap\HH}|W^{1/p}\langle F\rangle_R|^p\,dA
 \le2\,\|\one_{Q_I}\langle F\rangle_R\|_{L^p(W)}^p .
\]
Moreover, since $\int_RF\,dA=\int_{Q_I}(F_++F_-)\,dA$ and $|Q_I|\lesssim|R|$, the B\'ekoll\'e--Bonami condition on $W$ yields
\[
 \|\one_{Q_I}\langle F\rangle_R\|_{L^p(W)}
 \lesssim\|A_{Q_I}F_+\|_{L^p(W)}+\|A_{Q_I}F_-\|_{L^p(W)}
 \lesssim[W]_{B_p}^{1/p}\|F\|_{L^p(W_0)}.
\]
Combining these estimates, we arrive at 
\[
[W_0]_{A_p(\mathcal{S}_{\mathcal{R}})}=\sup_{R \in \mathcal{S}_{\mathcal{R}}} \| A_R \|^p_{L^p(W_0)\to L^p(W_0)} \lesssim_p [W]_{B_p}.
\]

\end{proof}

\begin{proof}[Proof of Theorem~\ref{cor:weighted}]

Recall that the reduction at the beginning of this section implies that it suffices to prove \eqref{eq:uniformweighted} for $f\in C_c(\HH;\H)$. To this end, fix a grid $\RR$, and choose $\psi_R=\one_{R\cap\HH}$ and $\varphi_R=\one_{R\cap\{\Im z<0\}}$. Recall also the reflected extension operator $J$ from the proof of Theorem~\ref{thm:main}, which satisfies $\|Jf\|_{L^p(W_0)}=\|f\|_{L^p(W)}$. Since $\int_{R\cap\{\Im\zeta<0\}}f(\bar\zeta)\,dA(\zeta)=\int_{\bar R\cap\HH}f\,dA$, we have
\[
 T_{\psi,\varphi}^{\mathcal S_\RR}Jf=L_\RR f\quad\text{on }\HH,
 \qquad f\in C_c(\HH;\H).
\]
Now $\mathcal S_\RR$ is $1/4$-sparse by Lemma~\ref{lem:sparse}, and hence Theorem~\ref{prop:sparseLp}, applied with $W_0$ in place of $W$, in conjunction with Lemma~\ref{lem:extension}, yields
\[
 \|L_\RR f\|_{L^p(W)}
 \le\|T_{\psi,\varphi}^{\mathcal S_\RR}Jf\|_{L^p(W_0)}
 \lesssim[W_0]_{A_p(\mathcal S_\RR)}^{\kappa_p}\|Jf\|_{L^p(W_0)}
 \lesssim[W]_{B_p}^{\kappa_p}\|f\|_{L^p(W)},
\]
where the implicit constants depend only on $p$. This is the estimate in \eqref{eq:uniformweighted}, which holds uniformly over the grid, and hence completes the proof.
\end{proof}

\section*{Declaration of AI assistance}The averaging over translations and dilations was well known to the authors, while the idea of inserting the factor $e^{-2i\theta}$ before averaging over rotations was inspired by \cite{DV,DPV}. The authors declare that ChatGPT Astra 6.0 was used in the search for suitable dyadic model operators, where it proposed the families $\mathcal{S}_\RR$ of crossing rectangles, and in the analysis of \cite[Theorem 2.1]{LP}, where it observed that the proof relies on the localization of the operators rather than on orthogonality. This observation led to the $L^p$ almost orthogonality principle in Lemma~\ref{lem:cotlar}, and with this at hand, the proof of Theorem~\ref{prop:sparseLp} follows the stopping-time argument of \cite{LP}. AI assistance was further used to improve the exposition and to detect minor errors while preparing this draft.

\end{document}